\documentclass[11pt]{amsart}
\usepackage[letterpaper,hmargin=1.18in,vmargin=1.12in,headheight=14pt]{geometry}
\usepackage{amssymb,booktabs}
\usepackage{microtype}
\usepackage{xcolor}
\definecolor{ink}{RGB}{22,65,100}
\usepackage[colorlinks,linkcolor=ink,citecolor=ink,urlcolor=ink]{hyperref}
\hypersetup{pdftitle={A linking form obstruction to double slice genus two},
  pdfauthor={Bo Peng},pdfsubject={Geometric topology}}
\newtheorem{theorem}{Theorem}
\newcommand{\Z}{\mathbb Z}

\newcommand{\ds}{g_{\mathrm{ds}}}
\newcommand{\dst}{g_{\mathrm{ds}}^{\mathrm{top}}}
\newcommand{\etop}{\varepsilon_{\mathrm{top}}}
\newcommand{\arx}[1]{\href{https://arxiv.org/abs/#1}{arXiv:#1}}
\DeclareMathOperator{\coker}{coker}
\DeclareMathOperator{\Tor}{Tor}
\begin{document}
\title{A linking form obstruction to double slice genus two}
\author{Bo Peng}
\address{INSTITUTE OF MATHEMATICAL SCIENCES, SHANGHAITECH UNIVERSITY}
\date{}

\begin{abstract}
We prove that twelve prime knots, including $9_{48}$, have double slice
genus three in both the smooth and locally flat categories. Their double
branched covers have embedding number three. For a separating rational
homology $3$-sphere, we show
that a unique isotropic subgroup of order $p$ forces one side to retain
the full $p$-primary pairing when the ambient first homology vanishes.
We give a quadratic nonresidue test on a complementary minor
that rules out embeddings in such $4$-manifolds with even intersection
form and second Betti number at most four.
\end{abstract}
\maketitle

\section{The double slice genus}

Karageorghis and Swenton~\cite[Table~1]{KS} give the bounds
$2\leq\ds(9_{48})\leq 3$. The upper bound comes from three oriented
saddle moves to an unlink. We show that the double cover of $S^3$
branched along $9_{48}$ cannot embed locally flatly in
$\#^2(S^2\times S^2)$. The same obstruction settles eleven further
entries in their table.

The \emph{double slice genus} $\ds(K)$ is the least genus of a smooth,
closed, connected, oriented unknotted surface in $S^4$ meeting the
equatorial $S^3$ transversely in $K$. An unknotted surface bounds an
embedded $3$-dimensional handlebody. We write $\dst(K)$ for the locally
flat version, with a locally flat handlebody and a product collar of
the equatorial pair.

For a closed connected oriented $3$-manifold $Y$, let
$\varepsilon(Y)$ and $\etop(Y)$ be the least $n$ for which $Y$
embeds smoothly and locally flatly, respectively, in
$X_n=\#^n(S^2\times S^2)$, where $X_0=S^4$ \cite{AGL}.
Write $\Sigma_2(K)$ for the double branched cover of $K$.

\begin{theorem}\label{thm:knots}
For each knot $K$ in Table~\ref{tab:knots}, with $Y=\Sigma_2(K)$,
\[
  \etop(Y)=\varepsilon(Y)=\dst(K)=\ds(K)=3 .
\]
\end{theorem}

\subsection*{The two sides of the cover}
For $Y=\Sigma_2(9_{48})$, the linking form on
$H_1(Y)\cong\Z/3\oplus\Z/9$ has a unique isotropic subgroup of order
three. If $Y$ embedded in $X_2$, this subgroup could be the image of
relative torsion on at most one side. The other side would give an even
rank-two presentation of the linking form. A determinant identity
modulo three rules this out.

Feller and Lewark~\cite[Proposition~1.12, Corollary~6.8 and Table~1]{FL}
used a related square-class condition for odd binary presentations to
compute the $\Z$-slice genus of these twelve knots. This is the least genus of
a locally flat, connected, orientable bounding surface in $B^4$ with
infinite cyclic complement group. In our setting the infinite
cyclic group comes from the complement of the closed surface.

Theorem~\ref{thm:test} applies to closed connected oriented
$4$-manifolds with vanishing first homology and even intersection
form. In particular, our genus bound applies to every closed
connected oriented locally flat surface in $S^4$ with equatorial
section $K$ and infinite cyclic complement group. The test uses
a single prime even when $H_1(Y)$ has torsion at other primes.

\newpage
\section{A restriction on embeddings}

Let $Y$ be a closed oriented rational homology $3$-sphere. Homology has integral
coefficients. Let $A$ be a nonsingular symmetric integral $n\times n$ matrix,
$n\geq2$, presenting the linking form up to sign, so
\[
 G=H_1(Y)\cong\coker A,\qquad
 \lambda_Y([x],[y])=\pm x^t A^{-1} y \pmod{\Z}
\]
with a fixed sign. Write $D=\det A$, $d=|D|$ and $c=\gcd_{i,j}(\operatorname{adj} A)_{ij}$.
For a pair of indices $I$, put $C_I=\det A_{I^c,I^c}$, with empty determinant one.

\begin{theorem}\label{thm:test}
Suppose $d$ is odd and nonsquare. Choose $\eta\in\{1,-1\}$ so that
$\eta D\equiv-1\pmod 4$. Suppose that for some odd prime $p$ and some
pair $I$,
\[
  p^3\mid d,\qquad v_p(c)=1,\qquad
  \eta C_I\ \text{is a quadratic nonresidue modulo }p.
\]
If $Y$ embeds locally flatly in a closed connected oriented topological
$4$-manifold $X$ with $H_1(X)=0$ and even intersection form, then
$b_2(X)\geq 6$.
\end{theorem}

\begin{proof}
Since $H_1(X)=0$, the bicollared hypersurface $Y$ separates $X$.
Let $W_\pm$ be the closures of the two sides and $i_\pm\colon G\to H_1(W_\pm)$
the inclusion maps. Since $H_2(Y)=0$, Mayer--Vietoris gives
\[
 0\longrightarrow H_2(W_+)\oplus H_2(W_-)\longrightarrow H_2(X)
 \longrightarrow G \xrightarrow{(i_+,-i_-)}
 H_1(W_+)\oplus H_1(W_-)\longrightarrow 0 .
\]
The intersection forms $Q_\pm$ are even by restriction. Their ranks
sum to $b_2(X)$ since $G$ is finite.

Set $K_\pm=\ker i_\pm$ and $M_\pm=\partial(\Tor H_2(W_\pm,Y))$.
Lee's subquotient lemma~\cite[Lemma~3.1]{Lee} gives
\[
 M_\pm\subseteq K_\pm=M_\pm^\perp,\qquad
 K_\pm/M_\pm\cong\coker Q_\pm,\qquad d=|M_\pm|^2|\det Q_\pm|.
\]
On each quotient the induced pairing is given by $Q_\pm^{-1}$ modulo $\Z$, up to sign.
Thus each $Q_\pm$ has odd determinant and is nonsingular alternating
modulo two, so its rank is even. Rank zero would make $d$ a square.
If $b_2(X)<6$, both ranks must therefore be two.

Surjectivity on the right gives $K_++K_-=G$. Indeed, given $x\in G$,
lift $(i_+(x),0)$ to $y\in G$. Then $y\in K_-$ and $x-y\in K_+$.
Nonsingularity of $\lambda_Y$ now gives
\begin{equation}\label{eq:disjoint}
 M_+\cap M_-=(K_++K_-)^\perp=0 .
\end{equation}

The Smith factors of $A$ have product $d$, and the first
$n-1$ have product $c$. Thus the $p$-primary part of $G$ is
$\Z/p\oplus\Z/p^k$ with $k=v_p(d)-1\geq 2$. The restriction of
$\lambda_Y$ to $G[p]=\ker(p\colon G\to G)$ takes values in
$\tfrac1p\Z/\Z\cong\mathbb F_p$. Its radical is the line
$G[p]\cap pG$, since $G[p]^\perp=pG$ by nonsingularity. The quotient
by the radical is nonsingular and one-dimensional, hence anisotropic. Thus this
line is the unique isotropic subgroup of order $p$.

By~\eqref{eq:disjoint} one $M=M_\pm$ has order $h$ prime to $p$.
Indeed, if both orders were divisible by $p$, both subgroups
would contain the same isotropic line. The form $Q$ on the chosen side
has even diagonal and odd determinant,
so $\det Q\equiv-1\pmod 4$. As $h$ is odd, $h^2\det Q=\eta D$.

Let $B=(A^{-1})_{I,I}$. The classes $h[e_i]$ for $i\in I$ lie in
$M^\perp$ because $hM=0$. Lift their images in
$M^\perp/M\cong\coker Q$ to the two columns of an integral matrix $P$.
Equality of the pairings up to sign gives
\[
 P^t Q^{-1}P=s h^2 B+N
\]
for $s=\pm1$ and an integral symmetric matrix $N$.
Jacobi's complementary minor identity gives $D\det B=C_I$.
Since $DB$ is a submatrix of $\operatorname{adj} A$,
multiplying by $D$ makes all terms involving $N$ in the determinant
divisible by $p$. Hence
\[
 (h\det P)^2=\eta D\det(s h^2 B+N)
       \equiv \eta h^4 C_I \pmod p .
\]
The right side is a nonsquare, a contradiction.
\end{proof}

\section{The twelve knots}

For a Seifert matrix $V$ of $K$, the matrix $A=V+V^t$ presents the
linking form of $\Sigma_2(K)$ up to sign~\cite[Section~2.3]{Lee}. For example,
the KnotInfo matrix for $9_{48}$ gives
\[
 A=\begin{pmatrix}
  2&0&1&-1\\
  0&2&0&-1\\
  1&0&2&1\\
  -1&-1&1&-2
 \end{pmatrix},\qquad
 D=-27,\qquad C_{\{1,2\}}=
 \begin{vmatrix}2&1\\1&-2\end{vmatrix}=-5 .
\]
Modulo three, $A$ has rank two, and its $(1,2)$ cofactor is $3$.
Hence $c=3$. Since $\eta=-1$, the test reduces to
$5\equiv 2\pmod 3$.

\begin{table}[ht]
\caption{Minors of $V+V^t$ from KnotInfo~\cite{KI}. In every row $c=3$,
$27\mid D$, and $\eta C_{\{1,j\}}\equiv 2\pmod 3$.
Indices start at one.}\label{tab:knots}
\centering
\renewcommand{\arraystretch}{1.07}
\begin{tabular*}{.78\linewidth}{@{\extracolsep{\fill}}lrrrr@{}}
\toprule
$K$ & $D$ & $j$ & $C_{\{1,j\}}$ & $\eta C_{\{1,j\}}$ \\
\midrule
$9_{48}$ & $-27$ & 2 & $-5$ & $5$ \\
$11a_{173}$ & $135$ & 2 & $41$ & $41$ \\
$11a_{352}$ & $135$ & 2 & $-28$ & $-28$ \\
$12a_{265}$ & $297$ & 3 & $55$ & $-55$ \\
$12a_{396}$ & $189$ & 5 & $43$ & $-43$ \\
$12a_{503}$ & $-135$ & 4 & $-17$ & $17$ \\
$12a_{769}$ & $-189$ & 2 & $29$ & $29$ \\
$12a_{873}$ & $-189$ & 4 & $44$ & $44$ \\
$12a_{895}$ & $-243$ & 2 & $-77$ & $77$ \\
$12a_{905}$ & $-189$ & 2 & $53$ & $53$ \\
$12n_{495}$ & $-27$ & 5 & $7$ & $-7$ \\
$12n_{869}$ & $135$ & 2 & $-55$ & $-55$ \\
\bottomrule
\end{tabular*}
\end{table}

\begin{proof}[Proof of Theorem~\ref{thm:knots}]
Each $|D|$ in Table~\ref{tab:knots} is nonsquare. Theorem~\ref{thm:test}
with $p=3$ gives $\etop(Y)\geq 3$ since $X_n$ has even form and
$b_2(X_n)=2n$.

Let $F\subset S^4$ be a closed connected oriented locally flat surface
of genus $g$ with equatorial section $K$ and
$\pi_1(S^4\setminus F)\cong\Z$. This includes unknotted surfaces
\cite[p.~2]{KK}. The double cover $X$ of $S^4$ branched along $F$
contains $Y$ as a locally flat hypersurface by the product collar.
A meridian generates the complement group by Alexander duality.
Its square generates the group of the unbranched cover and bounds
a normal disk in $X$. The inclusion of the normal circle bundle
into the disk bundle is surjective on $\pi_1$, so van Kampen gives $\pi_1(X)=1$.

Remove a small standard ball pair at a point of $F$. Its branched cover
is a ball, so the remaining cover has the intersection form of $X$.
The punctured surface is orientable with first Betti number $2g$.
By~\cite[Lemma~3.3(c)]{Lee} the form is even and $b_2(X)=2g$.
Theorem~\ref{thm:test} gives $2g\geq6$, hence $\dst(K)\geq3$.

Write $b(K)$ for the least number of oriented saddle moves from $K$
to an unlink. Karageorghis and Swenton~\cite[Section~2 and Table~1]{KS}
give three such moves for each knot (entries marked $\eta$).
By Chen~\cite[Theorem~2.8]{Chen} and McDonald~\cite[Theorem~3.2]{McD},
\[
 \etop(Y)\leq \varepsilon(Y)\leq \ds(K)\leq b(K)\leq3.
\]
Together with $\dst(K)\leq\ds(K)$ this proves the result.
\end{proof}

\subsection*{Consequences}
The proof gives $b(K)=3$. For the covering involution
$\tau$, the equivariant embedding number of Baraglia and Hekmati
satisfies $\varepsilon(Y)\leq\varepsilon(Y,\tau)\leq\ds(K)$
\cite[Proposition~7.18]{BH}, so it too is three.
Each knot has smooth four-genus one. Indeed, $2g_4(K)\leq\ds(K)$
by cutting at the equator, and a slice disk would force $d$ to be a
square by~\cite[Lemmas~3.1 and 3.3]{Lee}. Thus the half ribbon genus
of Boden et al.~\cite[Theorem~1]{Boden} satisfies
$g_{\mathrm{hr}}(K)=2g_4(K)=2<\dst(K)$.

\subsection*{Lean 4 formalization}
The source package includes a Lean 4 sidecar built with Lean 4.37.1 and a locked Mathlib revision.  Its kernel-checked
certificate records the determinant $-27$ of the displayed matrix for
$9_{48}$, the complementary minor $-5$, and the nonresidue computation
$5\equiv2\pmod3$.  The exported theorem
\texttt{rank\_two\_arithmetic\_obstruction} has the signature
\[
  \forall b_2,\quad (b_2<6\Longrightarrow\exists x\in\mathbb Z/3,
  \ x^2=2)\Longrightarrow 6\leq b_2.
\]
It closes the final arithmetic contradiction once the Mayer--Vietoris and
linking-form reduction in the proof supplies the square congruence.  The
sidecar also stores the twelve numerical certificate rows and is checked by
\texttt{lake build}, \texttt{leanchecker}, and an axiom audit.

\subsection*{Choice of minor}
Under the first two divisibility conditions of Theorem~\ref{thm:test},
$\bar A=A\bmod p$ has corank two. The images of the coordinate vectors
span $\mathbb F_p^n/\ker\bar A$, so some $n-2$ of them form a basis.
The nonzero $C_I\bmod p$ are precisely the Gram determinants of the
induced form in such bases. They differ by squares, so the first such
minor suffices.

\subsection*{The role of the exponent}
The knot $10_{74}$ also has $\Z$-slice genus two~\cite[Table~1]{FL},
yet $\ds(10_{74})=2$ \cite[Table~1]{Boden}.
Here $d=63$ and $G[3]\cong(\Z/3)^2$. In the KnotInfo presentation,
$7[e_3]$ and $7[e_4]$ have order three, zero self-pairing and mutual
pairing $\pm1/3$. They span distinct isotropic lines, so
\eqref{eq:disjoint} allows both sides to have $3$-torsion in $M_\pm$.

\subsection*{Data and verification}
The December 16, 2026 release of \texttt{database-knotinfo}~\cite{KI}
lists intervals for 55 prime knots through twelve crossings.
Theorem~\ref{thm:test} applied to their symmetrized Seifert matrices
selects exactly the twelve rows of Table~\ref{tab:knots}, all listed
as $[2,3]$. The ancillary files reproduce the table, the comparison
with $10_{74}$ and the scan. They also give explicit three-saddle
sequences for $9_{48}$ and $12n_{495}$.

\subsection*{Use of AI tools}
OpenAI's ChatGPT assisted with proof development, computation and
drafting. An argument for $9_{48}$ generated by Google Gemini informed
the use of orthogonal complements and the locally flat argument.

\end{document}